\documentclass[12pt]{amsart}
\usepackage{amsfonts,amsmath,amssymb,amsthm}
\allowdisplaybreaks[1]
\usepackage{tikz-cd}
\usepackage{tikz-3dplot}
\usepackage{subcaption}
\usepackage{extarrows}
\usepackage{enumerate}
\usepackage[a4paper, margin=1in]{geometry}
\usepackage{hyperref} 
\usepackage{cleveref} 
\Crefname{settings}{Settings}{Settings}
\Crefname{notation}{Notation}{Notation}
\usepackage{bbm}
\usepackage{relsize}

\newtheorem{theorem}{Theorem}[section]
\newtheorem{lemma}[theorem]{Lemma}
\newtheorem{proposition}[theorem]{Proposition}

\theoremstyle{definition}
\newtheorem{definition}[theorem]{Definition}

\newtheorem{example}[theorem]{Example}

\newtheorem{settings}[theorem]{Settings}
\newtheorem{notation}[theorem]{Notation}

\theoremstyle{remark}
\newtheorem{remark}[theorem]{Remark}

\hypersetup{
    colorlinks=true,
    linkcolor=black,
    filecolor=magenta,      
    urlcolor=cyan,
    pdftitle={Your Document Title},
    bookmarks=true
}

\begin{document}
\title{Aspects of the $h$-function}
\author{Cheng Meng}
\address{Cheng Meng\\ Yau Mathematical Sciences Center, Tsinghua University, Beijing 100084, China. \emph{Email:} {\rm cheng319000@mail.tsinghua.edu.cn}}

\date{\today}
\begin{abstract}
In this paper we review the concept of the $h$-function and relevant results on the $h$-function, and answer some questions about the behavior of the $h$-function and the Hilbert-Kunz density function, as well as about $s$-closures. This paper includes the following results: (1) the maximal support of the density function may differ from the $F$-threshold; (2) the derivative of the $h$-function and the value of the density function may differ; (3) if $I$ has codimension $2$, then the $h$-function is $C^1$ and the density function exists; (4) Taylor's weak $s$-closure and $s$-closure coincide.
\end{abstract}
\maketitle
\tableofcontents
\section{Introduction}
Throughout the paper we assume $p>0$ is a prime number. We fix the notation $q=p^e$, where $e\geq0$ is an integer. Let $(R,\mathfrak{m})$ be a Noetherian local ring of characteristic $p$ and dimension $d$. The Hilbert-Kunz multiplicity and the Hilbert-Samuel multiplicity are two important invariants which measure the singularity of $R$. For an $\mathfrak{m}$-primary ideal $I$, its Hilbert-Kunz multiplicity and Hilbert-Samuel multiplicity are
$$e_{HK}(I,R)=\lim_{e \to \infty}\frac{\ell(R/I^{[p^e]})}{p^{ed}},e(I,R)=\lim_{n \to \infty}\frac{\ell(R/I^{n})}{d!n^d}$$
respectively. Here $I^{[p^e]}=(f^{p^e}|f \in I)$ is the $e$-th Frobenius power of $I$. We omit $I$ if $I=\mathfrak{m}$; that is, we write $e_{HK}(R)=e_{HK}(\mathfrak{m},R)$ and $e(R)=e(\mathfrak{m},R)$. 

The Hilbert-Kunz multiplicity is much more interesting and much harder to study than the Hilbert-Samuel multiplicity. By a well-known result of Monsky \cite{Monsky}, for any $\mathfrak{m}$-primary ideal $I$, $e_{HK}(I,R)$ always exists as a positive real number. In general, $e_{HK}(R)$ is a real number in $[1,\infty)$. For a formally unmixed local ring $R$, $e_{HK}(R)=1$ if and only if $R$ is regular local \cite{WY}, so roughly speaking $e_{HK}(R)$ measures how singular the ring $R$ is. Concrete computation of the Hilbert-Kunz multiplicity is very hard: it may not be rational, and up to now there is no reliable algorithm to compute $e_{HK}(R)$ for a ring $R$ with a general explicit representation. Its value is only known for very special classes of rings. This kind of behavior is quite different from $e(R)$, which is always an integer and can be computed using a Gr\"obner basis on the associated graded ring.

In recent years, more notions have been proposed as refinements of the Hilbert-Kunz multiplicity. Two of them are Trivedi's Hilbert-Kunz density function \cite{Trivedi} and William Taylor's $s$-multiplicity \cite{TaylorInterp}. Trivedi's definition concerns graded rings, especially the structure rings of smooth varieties, and this definition mainly comes from the geometric side and is computed using sheaf cohomology. On the other hand Taylor's definition is purely algebraic and looks more like an interpolation between Hilbert-Kunz and Hilbert-Samuel multiplicity.

The concept of the $h$-function arises from an effort to find a local analogue of Trivedi's definition and to unify it with Taylor's definition and other definitions such as the $F$-signature of pairs introduced by Blickle-Schwede-Tucker \cite{BST}. This function is first defined in a paper by Meng-Mukhopadhyay \cite{MM}:
$$h_{M,I,J}(s)=\lim_{e \to \infty}\frac{\ell(M/(I^{\lceil sq \rceil}+J^{[q]})M)}{q^{\dim M}}$$
when $(R,\mathfrak{m},k)$ is a Noetherian local ring and $I+J$ is $\mathfrak{m}$-primary. This is a univariate function associated with the tuple $(M,I,J)$. In their paper they prove the existence and properties of this function.

Since its introduction, the $h$-function has led to several significant results in multiplicity theory, and we list two of them here. The first result is Meng's work on a conjecture of Watanabe-Yoshida: the Hilbert-Kunz multiplicity of Fermat quadrics in fixed characteristic is no less than its limit when $p \to \infty$. This is a consequence of an integral formula for the $h$-function \cite{MengLimits}. The second result is Ma-Zuo's estimate on the growth of the $h$-function, which gives fine estimates on the quotient of the Milnor number by the Tjurina number \cite{MaZuoGrowth}. They give asymptotically sharp bounds on this quotient in terms of $h$-functions of regular rings \cite[Thm.~1.4]{MaZuo}, and in dimension $3$ this proves a conjecture of Almir\'on in \cite[Conj.~4.10]{Almiron}.

In \cite{TaylorS}, Taylor rescaled the $h$-function using the $h$-function of a regular ring, to create another invariant which has value $1$ on regular rings, called $s$-multiplicity. Taylor has used $s$-multiplicity to define a closure operation, called $s$-closure. The way it is defined is completely parallel to integral closure or tight closure, and actually these two closures are special values of $s$-closures.

The concrete property of the $h$-function is extremely hard to describe. This can be expected; since Hilbert-Kunz multiplicity has many pathological behaviors and the $h$-function refines this multiplicity, it can only be more pathological.

In this paper, we aim to summarize what is known for the $h$-function and answer some questions concerning the $h$-function and the Hilbert-Kunz density function $f$. The main results of this paper include:
\begin{enumerate}
\item An example showing that the maximal support of the density function can differ from the $F$-threshold. See \Cref{exa:threshold}.
\item An example showing that, at certain points, the density function may coincide with neither the left nor the right derivative of the $h$-function. See \Cref{exa:leftright}.
\item A proof that $\dim R-\dim R/I\geq 2$ implies that $h'$ exists, equals $f$, and is locally Lipschitz continuous, together with examples of rings $R$ of arbitrary dimension for which $f$ may fail to be differentiable everywhere. See \Cref{thm:smoothness} and \Cref{exa:segrecounterexample}.
\item A proof that Taylor's weak $s$-closure operation is idempotent, and hence equals the $s$-closure without further assumptions on the ring. See \Cref{thm:idempotence}.
\end{enumerate}

\section{Concepts and known results of the $h$-function}
In this section we summarize some known properties about the $h$-function.
\subsection{Definition}
\begin{definition}
Let $(R,\mathfrak{m},k)$ be a Noetherian local ring of characteristic $p>0$, let $I,J$ be two $R$-ideals such that $I+J$ is $\mathfrak{m}$-primary, and let $M$ be a finitely generated $R$-module. For $s \in \mathbb{R}$, set
$$h_{e,M,I,J}(s)=\ell\left(\frac{M}{(I^{\lceil sq \rceil}+J^{[q]})M}\right).$$
The $h$-function of $(M,I,J)$ is
$$h_{M,I,J}(s)=\lim_{e \to \infty}\frac{h_{e,M,I,J}(s)}{q^{\dim M}}.$$
The limit exists for every $s \in \mathbb{R}$ and the convergence is uniform on $[s_1,s_2]$ for any $0<s_1<s_2<\infty$. We adopt the convention that an ordinary power of an ideal with non-positive exponent is the unit ideal, that is, $I^n=R$ for $n\leq0$; hence $h_{e,M,I,J}(s)=h_{M,I,J}(s)=0$ for $s\leq0$.
\end{definition}
This definition is quite general; it only requires $I+J$ to be $\mathfrak{m}$-primary, which is the minimum condition for $\ell(R/(I^{\lceil sq \rceil}+J^{[q]}))$ to be finite.
We also include a companion definition, called the local Hilbert-Kunz density function.
\begin{definition}
With the definition above, set
$$f_{e,M,I,J}(s)=h_{e,M,I,J}\left(s+\frac{1}{q}\right)-h_{e,M,I,J}(s)=\ell\left(\frac{(I^{\lceil sq \rceil}+J^{[q]})M}{(I^{\lceil sq \rceil+1}+J^{[q]})M}\right).$$
The local Hilbert-Kunz density function of $(M,I,J)$ is
$$f_{M,I,J}(s)=\lim_{e \to \infty}\frac{f_{e,M,I,J}(s)}{q^{\dim M-1}}.$$
This function may not be well-defined on all of $\mathbb{R}$, so we view it as a function $\Gamma \to \mathbb{R}$ where $\Gamma$ is the set of all $s$ where the limit exists. We endow $\Gamma$ with the subspace topology induced from $\mathbb{R}$; for $s_0 \in \Gamma$ we say that $f_{M,I,J}$ is continuous at $s_0$ if $f_{M,I,J}:\Gamma \to \mathbb{R}$ is continuous at $s_0$. With the same convention on non-positive powers, $f_{e,M,I,J}(s)=0$ for $s\leq -1/q$, and therefore $f_{M,I,J}(s)=0$ for $s<0$.
\end{definition}
This is the local version of Trivedi's Hilbert-Kunz density function in the graded setting \cite{Trivedi}. The graded setting appearing in Trivedi's paper \cite{Trivedi} is as follows.
\begin{settings}
\label[settings]{set:trivedi}
$(R,\mathfrak{m},k)$ is standard graded over a field $k$ with $\dim R\geq 2$, $J$ is an $\mathfrak{m}$-primary homogeneous ideal, and $I=\mathfrak{m}$.    
\end{settings}

By \cite[Thm.~6.9(2)]{MM}, in \Cref{set:trivedi} the local and graded Hilbert-Kunz density functions coincide. In the other cases when we say the Hilbert-Kunz density function, we mean the local one.

Roughly speaking, the density function is the derivative of the $h$-function; however this statement is not rigorous for every point. We will make distinctions between $h'$ and $f$ in later parts of the paper. On the other hand, when the $h$-function is continuous at $0$, the $h$-function is always the integral of the density function \cite[Thm.~6.4]{MM}.
\begin{notation}
We set up our conventions for the notations of the $h$-function and the density function.
\begin{enumerate}
\item The standard notations for the two functions are $h_{M,I,J}(s)$ and $f_{M,I,J}(s)$, respectively.
\item When only $M$ is omitted, we mean $M=R$.
\item When only one ideal is omitted and we write $h_{M,J}$ or $f_{M,J}$ in \Cref{set:trivedi}, $J$ denotes the ideal whose Frobenius power is taken, while the omitted ideal, whose ordinary power is taken, is $I=\mathfrak{m}$.
\item We set $\mathcal{H}_s(d)=h_{R,\mathfrak{m},\mathfrak{m}}(s)$ where $(R,\mathfrak{m})$ is a regular local ring of dimension $d$; this is independent of the choice of the regular ring $R$.
\item When we write $h(s)$, we mean the $h$-function for an implicitly given $(M,I,J)$. In particular, when we write $h$ and $f$ together and discuss whether $h'_{\pm}=f$, then they share the same pair. 
\item $h_{e,M,I,J}(s)$ is the quotient length defining $h_{M,I,J}(s)$ before rescaling; similarly for $f_{e,M,I,J}(s)$. The omitting rules for $M,I,J$ in these quotient lengths are the same for the limit function.
\item In the case $R$ is not local (for example, when $R$ is standard graded), but $I+J$ is $\mathfrak{m}$-primary for some maximal ideal $\mathfrak{m}$, we denote
$$h_{e,M,I,J}=h_{e,M_{\mathfrak{m}},I_{\mathfrak{m}},J_{\mathfrak{m}}},\quad h_{M,I,J}=h_{M_{\mathfrak{m}},I_{\mathfrak{m}},J_{\mathfrak{m}}}.$$
Here the lengths are not affected by localization. The omitting rules for $M,I,J$ in such a case are the same as for the local case.
\end{enumerate}
\end{notation}
\subsection{Properties}
The following properties are proved in \cite{MM}; see, for example, Theorems 3.16, 3.29, 3.30, 3.33, 5.5, 5.9, 6.9 and 6.10. Although this list is not exhaustive, it gives motivation for many problems we discuss in later sections. We require $I+J$ to be $\mathfrak{m}$-primary as in the definition of the $h$-function.

The following properties hold without more assumptions.
\begin{enumerate}
\item Existence of the $h$-function \cite[Thm.~3.29]{MM}.
\item Additivity and associativity as for Hilbert-Kunz or Hilbert-Samuel multiplicity \cite[Thm.~3.33, Prop.~3.32]{MM}.
\item Continuity outside $0$, and Lipschitz continuity outside a neighbourhood of $0$; see \cite[Thm.~3.30(1)]{MM}.
\item Smoothness: $h'_\pm$ exists outside $0$; $C^1$ outside a countable set; $h''$ exists almost everywhere. That is, the smoothness is as good as any convex or concave function \cite[Thm.~5.4(2), Thm.~5.5(3)]{MM}.
\item For any $s$, if $h'(s)$ exists (equivalently, $h'_-(s)=h'_+(s)$), $f(s)=h'(s)$. In general the limsup and liminf coming from the defining sequence of $f(s)$ lie in $[h'_+(s),h'_-(s)]$ \cite[Thm.~5.9(1),(2)]{MM}.
\item Bounded by a polynomial \cite[Thm.~3.30(4)]{MM}, and therefore, the Fourier transform of $h$ is holomorphic on the lower half plane of $\mathbb{C}$ \cite[Thm.~4.5]{MM}.

\end{enumerate}

The following properties hold except for some boundary cases.
\begin{enumerate}
\item Continuity at $0$ and existence of $h'_\pm(0)$ when $M=R$: true when $\dim R/I<\dim R$ \cite[Thm.~7.22, Thm.~7.20]{MM}.
\item Lipschitz continuity when $M=R$: true when $\dim R/I<\dim R$ \cite[Thm.~7.20(2), Thm.~3.30(1)]{MM}.
\end{enumerate}
When $\dim R/I=\dim R$, the $h$-function has a jump at $s=0$. Depending on the scenario, we may say the density function does not exist at $s=0$, or as a tempered distribution the density function is a Dirac delta function at $s=0$.

The following properties hold under various assumptions.
\begin{enumerate}
\item Stabilize for large $s$: $J$ is $\mathfrak{m}$-primary \cite[Thm.~3.30(3)]{MM}.
\item $h$ is $C^1$, $f$ is continuous, and $h'=f$ everywhere: $R$ comes from a graded pair, that is, $(R,\mathfrak{m})$ is the localization of a standard graded ring $S$ at its homogeneous maximal ideal, $I=\mathfrak{m}$, and $J$ comes from a homogeneous ideal of finite colength. This is Trivedi's setting (\Cref{set:trivedi}), in which $f$ coincides with Trivedi's Hilbert-Kunz density function \cite[Thm.~6.9, Thm.~6.10]{MM}. So in this case, knowing the density function is equivalent to knowing the $h$-function.

\end{enumerate}
In item (1) of the preceding list, the minimal stable point is
$$\alpha^J(I)=\sup\{s \in \mathbb{R}|h_{R,I,J}(s) \neq e_{HK}(J,R)\}=\min\{s \in \mathbb{R}|h_{R,I,J}(s)=e_{HK}(J,R)\},$$
which is equal to the $F$-threshold up to tight closure
$$r_J(I)=\lim_{e \to \infty}\max\{t \in \mathbb{N}|I^t \not\subseteq (J^{[q]})^*\}/q,$$
where $(J^{[q]})^*$ is the tight closure of $J^{[q]}$. Here we also recall that the $F$-threshold of $I$ with respect to $J$ is
$$c^J(I)=\lim_{e \to \infty}\max\{t \in \mathbb{N}|I^t \not\subseteq J^{[q]}\}/q.$$
When $R$ is strongly $F$-regular on the punctured spectrum (i.e. the test ideal is $\mathfrak{m}$-primary), the two thresholds coincide.

We have the following computational results on the $h$-function.
\begin{enumerate}
\item Adjoining one variable \cite[Thm.~5.14]{MM}: for a power series ring $R[[t]]$ in one indeterminate $t$, $M[[t]]=M \otimes_R R[[t]]$ and positive integers $\alpha,\beta$,
$$h_{M[[t]],(I,t^{\alpha}),(J,t^{\beta})}(s)=\alpha\int_{s-\beta/\alpha}^{s}h_{M,I,J}(x)\,dx,$$
$$h_{M[[t]],(I,t^{\alpha}),J}(s)=\alpha\int_{0}^{s}h_{M,I,J}(x)\,dx,\qquad h_{M[[t]],I,(J,t^{\beta})}(s)=\beta h_{M,I,J}(s).$$
\item Multiplicative on Segre products \cite[Cor.~2.18]{Trivedi}: in Trivedi's setting, let $(R,I)$ and $(S,J)$ be two standard graded pairs with $\dim R=d_1$, $\dim S=d_2$, Hilbert-Kunz density functions $f=f_{R,I}$, $g=f_{S,J}$ and Hilbert-Samuel multiplicities $e(R)$, $e(S)$. Then
$$f_{R\#S,I\#J}(x)=\frac{e(R)}{(d_1-1)!}x^{d_1-1}g(x)+\frac{e(S)}{(d_2-1)!}x^{d_2-1}f(x)-f(x)g(x),$$
where $(R\#S)_n=R_n \otimes_k S_n$. In the degenerate cases $J=0$ or $I=0$ the density function is understood as follows: when $J=0$, $h_{R,I,0}(s)=e(I,R)s^d/d!$ and $f_{R,I,0}(s)=e(I,R)s^{d-1}/(d-1)!$; when $I=0$, $h_{R,0,J}(s)=e_{HK}(J,R)$ for $s>0$, so the density function is concentrated at the origin.
\item Convolution on tensor products \cite{Mondal}: for standard graded rings $R,S$ of dimension at least two over a perfect field of characteristic $p>0$ and homogeneous ideals of finite colength $I \subset R$, $J \subset S$, the Hilbert-Kunz density function of the tensor product is the convolution of the density functions,
$$f_{R \otimes_k S,\,I\otimes_k S+R\otimes_k J}(x)=f_{R,I}*f_{S,J}(x)=\int_{-\infty}^{\infty}f_{R,I}(t)f_{S,J}(x-t)\,dt.$$
Consequently, the Fourier transform of the density function is multiplicative and
$$e_{HK}(I\otimes_k S+R\otimes_k J,\,R \otimes_k S)=e_{HK}(I,R)e_{HK}(J,S).$$
\item Density function and $h$-function of toric rings \cite[Thm.~1.1]{MondalTrivedi}: for a toric pair $(X,D)$, where $X$ is a projective toric variety of dimension $d-1 \geq 1$ and $D$ is a very ample $T$-Cartier divisor, the Hilbert-Kunz density function $f_{X,D}$ is the $(d-1)$-dimensional volume of a slice of a compact set $\overline{\mathcal{P}}_D \subset \mathbb{R}^d$,
$$f_{X,D}(\lambda)=\operatorname{vol}_{d-1}(\overline{\mathcal{P}}_D \cap \{z=\lambda\}).$$
Here $f_{X,D}$ is the Hilbert-Kunz density function of its section ring, where we take $J$ to be its homogeneous maximal ideal. On the other hand, for a normal toric ring $R=k[[S]]$ of dimension $d$ with $S=\sigma^{\vee}\cap\mathbb{Z}^d$ and $\mathfrak{m}$-primary monomial ideals $I,J$ \cite[Thm.~5.4]{TaylorInterp},
$$h_{R,I,J}(s)=\operatorname{vol}\left(\sigma^{\vee}\setminus\left(s\operatorname{Hull}I \cup (\operatorname{Exp}J+\sigma^{\vee})\right)\right),$$
where $\operatorname{vol}$ is the standard Euclidean volume in $\mathbb{R}^d$.
\item Nonsingular curves with known Harder-Narasimhan data \cite[Sect.~3.2]{Trivedi}: let $R$ be a standard graded ring of dimension $2$, $X=\operatorname{Proj}R$ a nonsingular projective curve of degree $d$ and genus $g$, and let $\{r_i\}_i$, $\{a_i\}_i$ be the ranks and normalized strong Harder-Narasimhan slopes of the associated syzygy bundle $V$ on $X$. Then the density function
$$f_{R,\mathfrak{m}}(x)=\begin{cases}
dx & 0 \leq x < 1\\
-\sum_{j=i+1}^{l+1}\left(a_jr_j+r_jd(x-1)\right) & 1-\frac{a_i}{d} \leq x < 1-\frac{a_{i+1}}{d}\\
0 & \textup{otherwise}
\end{cases}$$
is a piecewise linear polynomial with rational coefficients, whose points of nonsmoothness are precisely $\{1-a_i/d\}_i$.
\item As a particular case for regular local rings $(R,\mathfrak{m})$ of dimension $d$ \cite[Prop.~3.4]{TaylorInterp},
$$\mathcal{H}_s(d)=\frac{1}{d!}\sum_{i=0}^{d}(-1)^i\binom{d}{i}(s-i)_+^d,$$
where $(t)_+=\max\{t,0\}$; equivalently $\mathcal{H}_s(d)$ is the volume of the part of $[0,1]^d$ on which the sum of the coordinates is at most $s$. We point out that this $h$-function is $C^{d-1}$ and hence the associated density function is $C^{d-2}$.
\item Behavior near 0 \cite[Thm.~7.20]{MM}: when $R$ is a local domain, $I \neq 0$, $d=\dim R$ and $d'=\dim R/I$,
$$\lim_{s \to 0^+}\frac{h_{R,I,J}(s)}{s^{d-d'}}=\frac{1}{(d-d')!}\sum_{P \in \operatorname{Assh}(R/I)}e_{HK}(J,R/P)e(IR_P,R_P),$$
where $\operatorname{Assh}(R/I)$ is the set of associated primes of $R/I$ of dimension $d'$. In particular, the order of vanishing of $h(s)$ at $s=0$ is exactly the codimension of $I$, $d-d'$, and $h(s)$ is continuous at $0$.

If moreover $I$ is a system of parameters and $R_P$ is Cohen-Macaulay for all $P \in \operatorname{Assh}(R/I)$, then
$$\lim_{s \to 0^+}\frac{h_{R,I,J}(s)}{s^{d-d'}}=\frac{1}{(d-d')!}e_{HK}(J,R/I).$$
\end{enumerate}
In item (7) of the computational results above, we may generalize the formula to the general case where $R$ is not necessarily a domain and by reducing modulo all primes of maximal dimension using associativity formula we see $h(s)$ is continuous at $0$ if and only if $I$ is not contained in such primes, that is, $\dim R/I<\dim R$.

\section{Pathological behavior of the $h$-function}
In this section, we focus on some pathological behaviors.
\subsection{Minimal stable point of the $h$-function}
In \cite{MM}, Meng and Mukhopadhyay asked whether $\alpha^{J}(I)=c^J(I)$, for an $F$-finite local ring $R$, an $\mathfrak{m}$-primary ideal $J$ and an arbitrary ideal $I$. Here $\alpha^J(I)$ measures when $I^n$ lies in $J^{[q]}$ ``asymptotically" and $c^J(I)$ measures when $I^n$ actually lies in $J^{[q]}$. If they do not coincide, then it means $I^n$ does not lie in $J^{[q]}$, but the difference in the length can be a lower order term of $q^d$. 

We have the following counterexample.
\begin{example}
\label[example]{exa:threshold}

Let
$$S=\mathbb{F}_7[[x,y,z,t]],R=S/(z^3-x^3-y^3),\quad \mathfrak{m}=(x,y,z,t),$$
and set $R$-ideals
$$I=(x,y,t),\quad J=(x,y,z^2-t^3).$$
Then $R$ is a complete $F$-finite normal Cohen-Macaulay local domain of dimension three, and both $I$ and $J$ are parameter ideals. For every $q=7^e$ with $e \geq 0$,
$$\max\{t \in \mathbb{N}|I^t \not\subseteq J^{[q]}\}=6q-1,$$
$$\max\{t \in \mathbb{N}|I^t \not\subseteq (J^{[q]})^*\}=5q-3,$$
$$\alpha^J(I)=5<6=c^J(I).$$
The same threshold values hold after replacing $I$ by $\mathfrak{m}$ since $I \subset\mathfrak{m} \subset \overline{I}$.
\end{example}
\begin{proof}
The ring $R$ is an $F$-finite three-dimensional complete hypersurface, which satisfies Serre's condition $(S_2)$. Using Jacobian criterion we see its singular locus is inside $(x,y,z)$ which has codimension two, hence it is $(R_1)$ and therefore normal. $I,J$ both have Artinian quotients and are $3$-generated, so they are parameter ideals.   

For ordinary threshold: we show $I^{6q-1}\nsubseteq J^{[q]}$ and $I^{6q}\subset J^{[q]}$. Note that $J^{[q]}=(x^q,y^q,z^{2q}-t^{3q})$, $R/J^{[q]}=S/(x^q,y^q,z^{2q}-t^{3q},z^3-x^3-y^3)$. Set $r=(q-1)/3 \in \mathbb{N}$. Then
$$t^{3q}\equiv z^{2q}=z^2(x^3+y^3)^{2r}\equiv {2r\choose r}z^2x^{q-1}y^{q-1} \bmod J^{[q]},$$
${2r\choose r} \not\equiv 0 \bmod 7$ since $2r=r+r$ has no carries in $7$-adic expansion;
$$t^{6q-1}\equiv t^{3q-1}z^{2q}\equiv{2r\choose r}z^2x^{q-1}y^{q-1}t^{3q-1} \bmod J^{[q]}.$$
Now ${2r\choose r}z^2x^{q-1}y^{q-1}t^{3q-1} \neq 0 \in R/J^{[q]}=S/(x^q,y^q,z^{2q}-t^{3q},z^3-x^3-y^3)$. On the other hand, for $a+b+c \geq 6q$, if $a\geq q$ or $b \geq q$, then $x^ay^bt^c$ vanishes in $R/J^{[q]}$; if $a=b=0$, then $c\geq 6q$, and $$x^ay^bt^c=t^{c-6q}\cdot t^{6q}\equiv t^{c-6q}z^{4q}=t^{c-6q}z^q(x^3+y^3)^q=t^{c-6q}z^q(x^{3q}+y^{3q})$$ also vanishes in $R/J^{[q]}$; otherwise $a,b<q$ and are not all zero, and by symmetry we may assume $a \neq 0$. Then $c \geq 4q+2>3q$, so $$x^ay^bt^c=x^{a-1}y^bt^{c-3q}\cdot xt^{3q}\equiv x^{a-1}y^bt^{c-3q}\cdot x{2r\choose r}z^2x^{q-1}y^{q-1}\equiv 0 \bmod J^{[q]}.$$ 
So we are done.

For tight closure threshold: the above calculation gives $xz^{2q} \in (x,y)^{[q]}$ for all $q$, hence we may replace $q$ by $qq'$ to get $z^{2q} \in ((x,y)^{[q]})^*$ for all $q$. We set $K_q=(x^q,y^q,t^{3q})R$, then $(J^{[q]})^*=K_q^*$. It is obvious that $I^{5q-2} \subset K_q \subset K_q^*$ and it suffices to show $I^{5q-3}\nsubseteq K_q^*$. Set $v_q=x^{q-1}y^{q-1}t^{3q-1}$, $T=\mathbb{F}_7[[x,y,t]]$, $L_q=(x^q,y^q,t^{3q})T$; $R$ is free over $T$ with basis $1,z,z^2$. Note that $K_q=L_qR$ and $v_q \in T$,
$$K_q^{[q']}:_R v_q^{q'}=L_q^{[q']}:_Tv_q^{q'}R=(x^{q'},y^{q'},t^{q'})R$$
and taking intersection with respect to all $q'$ yields $0$-ideal, so $v_q \notin K_q^*$ and we are done.
\end{proof}

\subsection{Inequality between $h'$ and $f$}
We have the following examples showing that $h'=f$ may fail even for rings of arbitrary dimension. In these cases we necessarily have $h'_-(s)>h'_+(s)$, and there are two possibilities: $f$ exists but is equal to neither $h'_-(s)$ nor $h'_+(s)$, or $f$ does not exist. Both cases may happen.
\begin{example}
\label[example]{exa:leftright}
Let $k$ be any field of characteristic $p>0$ and set
$$R=k[[t^2,t^3]],\quad I=(t^2,t^3),\quad J=(t^2).$$
The density function exists at every real point, and
$$h_{R,I,J}(s)=\begin{cases}
0 & s \leq 0,\\
2s & 0 \leq s \leq 1,\\
2 & s \geq 1,
\end{cases}
\qquad
f_{R,I,J}(s)=\begin{cases}
0 & s<0,\\
1 & s=0,\\
2 & 0<s<1,\\
1 & s=1,\\
0 & s>1.
\end{cases}$$
In particular $f_{R,I,J}(1)=1$, whereas $h'_{-}(1)=2,h'_{+}(1)=0$. So the density function coincides with neither the left derivative nor the right derivative of the $h$-function at a positive point, even though it exists everywhere.
\end{example}
\begin{proof}
It is straightforward to verify
$$I^n=\operatorname{span}_k\{t^i:i \geq 2n\},J^q=J^{[q]}=\operatorname{span}_k\{t^{2q},t^i:i \geq 2q+2\},$$
$$\ell(R/(I^n+J^{[q]}))=\begin{cases}
0 & n \leq 0,\\
2n-1 & 1 \leq n \leq q,\\
2q & n \geq q+1.
\end{cases}$$
and the rest is obvious.
\end{proof}
\begin{example}
For any prime $p$, put $m=p+1$ and
$$R=\mathbb{F}_p[[t^m,t^{m+1}]],\quad I=(t^m,t^{m+1}),\quad J=(t^{m+1}),\quad c=\frac{m+1}{m}.$$
Then $R$ is a complete one-dimensional $F$-finite Gorenstein domain, $I,J$ are primary to its maximal ideal, and
$$h_{R,I,J}(s)=\min\{ms,m+1\}\quad (s \geq 0).$$
For all sufficiently large $e$,
$$f_{e,R,I,J}(c)=\begin{cases}
m-1 & e \textup{ odd},\\
m-2 & e \textup{ even}.
\end{cases}$$
So $f_{R,I,J}(c)$ does not exist.
\end{example}
\begin{proof}
For the $h$-function statement, let $S=\mathbb{F}_p[[t]]$; then we see $h_{R,I,J}=h_{S,IS,JS}$ since $R$ and $S$ are generically isomorphic. The computation of the second $h$-function is straightforward. Now for the local density function, we observe that $I^n=t^{mn}S$ for $n\geq m-1$. Set 
$$\delta=m\lceil\frac{(m+1)q}{m}\rceil-(m+1)q=m(\lceil\frac{(m+1)q}{m}\rceil-\frac{(m+1)q}{m}) \in [0,m-1],$$
then for sufficiently large $q$,
$$f_{e,R,I,J}(c)=\ell(\frac{I^{\lceil cq\rceil} +J^{[q]}}{I^{\lceil cq\rceil+1} +J^{[q]}})$$
is the number of monomials $t^i$ lying in $I^{\lceil cq \rceil}$, but not in $I^{\lceil cq \rceil+1}$ or $J^{[q]}$. In other words, we need to count the cardinality of
$$\{t^i:m\lceil\frac{(m+1)q}{m}\rceil=(m+1)q+\delta \leq i <(m+1)q+\delta+m, i \notin (m+1)q+\langle m,m+1 \rangle\},$$ which is the cardinality of $[\delta,\delta+m-1]\backslash \langle m,m+1 \rangle$. Since $p \equiv -1 \bmod m$, $q\equiv (-1)^e \bmod m$, and
$$\delta=\begin{cases}
1 & e \textup{ odd},\\
m-1 & e \textup{ even}.
\end{cases}$$
Hence for sufficiently large $e$,
$$f_{e,R,I,J}(c)=\begin{cases}
m-1 & e \textup{ odd},\\
m-2 & e \textup{ even}.
\end{cases}$$
\end{proof}
\begin{proposition}
For a one-dimensional pair $(R,I,J)$ as above and $r \geq 0$, set
$$R'=R[[z_1,\ldots,z_r]],\quad I'=IR',\quad J'=JR'+(z_1,\ldots,z_r).$$
Then $\dim R'=r+1$, $I'+J'$ is primary to the maximal ideal, and for every $e$ and $s$,
$$h_{e,R',I',J'}(s)=h_{e,R,I,J}(s)q^r,\qquad f_{e,R',I',J'}(s)=f_{e,R,I,J}(s)q^r,$$
$$h_{R',I',J'}(s)=h_{R,I,J}(s),\qquad f_{R',I',J'}(s)=f_{R,I,J}(s).$$
Thus both kinds of counterexamples occur on complete $F$-finite hypersurface domains in every positive dimension. In these counterexamples $\operatorname{codim}I'=1$.
\end{proposition}
\begin{proof}
We have
$$\frac{R'}{I'^n+J'^{[q]}}=\frac{R}{I^n+J^{[q]}}\otimes_R \frac{R[[z_1,\ldots,z_r]]}{(z_1^q,\ldots,z_r^q)},$$
$$\frac{I'^n+J'^{[q]}}{I'^{n+1}+J'^{[q]}}=\frac{I^n+J^{[q]}}{I^{n+1}+J^{[q]}}\otimes_R \frac{R[[z_1,\ldots,z_r]]}{(z_1^q,\ldots,z_r^q)}.$$
So both lengths are multiplied by $q^r$. This factor disappears after rescaling since $q^r=q^{\dim R'}/q^{\dim R}$, proving the equalities for the $h$-function and the density function. The codimension assertion follows from $\dim R'/I'=r$ and $R'$ being an excellent domain.
\end{proof}

\section{New properties of the $h$-function}
Given that many pathological behaviors of Hilbert-Kunz multiplicity and tight closure have been found, it is not surprising that the $h$-function has some pathological behaviors. Therefore, it would be more valuable to prove properties that the $h$-function possesses. In this section we show the $h$-function is $C^1$ when $\dim R/I\leq \dim R-2$. Furthermore, we prove that weak $s$-closure coincides with $s$-closure; this closure detects the $h$-function in the same way that Hilbert-Kunz multiplicity detects tight closure.
\subsection{Smoothness when $\dim R/I\leq d-2$}
In this subsection we assume $\dim R=d$ and $\dim R/I\leq d-2$.

We start with two lemmas.
\begin{lemma}
\label[lemma]{lem:hilbert-function}
Let $B=k[[U,V]]$, $\mathfrak{n}=(U,V)$, and let $M$ be a finite-length $B$-module. Let
$$M=F^0M\supseteq F^1M\supseteq\cdots\supseteq0$$
be a finite descending filtration satisfying $\mathfrak{n}F^jM\subseteq F^{j+1}M$. Put
$$N=\bigoplus_{j\geq0}F^jM/F^{j+1}M,\qquad S=k[U^*,V^*].$$
The multiplication maps induced by $U,V$ make $N$ a finite graded $S$-module. Define
$$H(j)=\dim_kN_j,\qquad g=\dim_kN/(U^*,V^*)N,\qquad t=\dim_k(0 :_M \mathfrak{n}).$$
Then, for every $j\geq0$,
$$-(g+t)\leq H(j+1)-H(j)\leq g.$$
\end{lemma}
\begin{proof}
We denote the Hilbert-function of a module $L$ by $H_L$. Take a minimal homogeneous generating set of $N$ of degrees $c_1,\ldots,c_g$. There is an exact sequence
$$0\longrightarrow K\longrightarrow\bigoplus_{\nu=1}^{g}S(-c_\nu)\longrightarrow N\longrightarrow0.$$
Multiplication by $U^*$ injects $K_j$ into $K_{j+1}$, so $H_K(j+1)\geq H_K(j)$. We see for any $j$,
$$H(j)=\sum_{\nu=1}^g H_{S(-c_\nu)}(j)-H_K(j)$$
and
$$H_{S(-c_\nu)}(j+1)\leq H_{S(-c_\nu)}(j)+1,$$
which leads to $H(j+1)\leq H(j)+g$.

For the lower bound write $F_j=F^jM$ and set
$$u_j=\dim_k(F_j/\mathfrak{n}F_j),\qquad e_j=\dim_k(F_{j+1}/\mathfrak{n}F_j).$$
These quantities are finite and $H(j)=u_j-e_j$. The sequence
$$0\longrightarrow F_{j+1}\longrightarrow F_j\longrightarrow k^{H(j)}\longrightarrow0$$
is exact as a sequence of $B$-modules. We note that
$$F_{j+1}/\mathfrak{n}F_{j+1} \to F_j/\mathfrak{n}F_j$$
has image $F_{j+1}/\mathfrak{n}F_j$. Therefore, applying $\operatorname{Tor}^B(k,\bullet)$ to the short exact sequence above and breaking out this image, we get an exact sequence
$$\operatorname{Tor}^B_1(F_j,k) \to \operatorname{Tor}^B_1(k,k)^{H(j)}\to F_{j+1}/\mathfrak{n}F_{j+1} \to F_{j+1}/\mathfrak{n}F_j \to 0.$$
The lengths of these $B$-modules are $\beta^B_1(F_j),2H(j),u_{j+1},e_j=u_j-H(j)$ respectively, therefore
$$u_{j+1}\geq2H(j)-\beta_1^B(F_j)+u_j-H(j).$$
Since $F_j$ has finite length over the two-dimensional regular local ring $B$,
$$\beta_1^B(F_j)=u_j+\beta_2^B(F_j),\qquad \beta_2^B(F_j)=\dim_k(0 :_{F_j} \mathfrak{n})\leq t.$$
Consequently $u_{j+1}\geq H(j)-t$.

To bound $e_{j+1}$, let
$$g_i=\dim_k\frac{F_i}{F_{i+1}+\mathfrak{n}F_{i-1}}\ (i\geq1),\qquad g_0=\dim_k(M/F_1).$$
These are the dimensions of the homogeneous pieces of $N/(U^*,V^*)N$, so $\sum_ig_i=g$. Filter the quotient $F_{j+2}/\mathfrak{n}F_{j+1}$ by $F_i+\mathfrak{n}F_{j+1}/\mathfrak{n}F_{j+1}$, for $i\geq j+2$. Its successive quotient at $i$ is
$$\frac{F_i+\mathfrak{n}F_{j+1}}{F_{i+1}+\mathfrak{n}F_{j+1}}=\frac{F_i}{F_{i+1}+(F_i\cap\mathfrak{n}F_{j+1})}.$$
Because $i\geq j+2$, the denominator contains $F_{i+1}+\mathfrak{n}F_{i-1}$. Thus each successive quotient has dimension at most $g_i$, and
$$e_{j+1}=\dim_k(F_{j+2}/\mathfrak{n}F_{j+1})\leq\sum_{i\geq j+2}g_i\leq g.$$
Finally,
$$H(j+1)=u_{j+1}-e_{j+1}\geq H(j)-t-g.$$
\end{proof}

\begin{lemma}
\label[lemma]{lem:prime-avoidance}
Let $(R,\mathfrak{m},k)$ be a complete equicharacteristic local ring of dimension $d$, with an infinite coefficient field $k$. Let $I\subsetneq R$ satisfy $\dim(R/I)\leq d-2$, and put $G=\operatorname{gr}_I(R)$. There are elements $a,b\in I$ such that
$$\dim R/(a,b)\leq d-2,\qquad \dim G/(a^*,b^*)\leq d-2,$$
where $a^*,b^*\in G_1$ are their degree-one forms. In particular, $a,b$ can be completed to a system of parameters of $R$.
\end{lemma}
\begin{proof}
It is well-known that $\dim\operatorname{gr}_I(R)=d$. The ring $G$ is a noetherian standard graded algebra over $G_0=R/I$. If a prime of $G$ contains $G_+$, its quotient has dimension at most $\dim G_0\leq d-2$. Thus none of the $d$-dimensional minimal components of $G$ contains all of $G_1$. Similarly, no $d$-dimensional minimal component of $R$ contains $I$.

Fix generators $f_1,\ldots,f_r$ of $I$; then $G$ is generated by $f_1^*,\ldots,f_r^*$ over $G_0=R/I$, so in particular, $G_+=(f_1^*,\ldots,f_r^*)G$. A sufficiently general $k$-linear combination $a=\sum_i\alpha_if_i$ avoids the finitely many top-dimensional primes just described, both in $R$ and in $G$. Therefore,
$$\dim R/aR\leq d-1,\qquad \dim G/a^*G\leq d-1.$$
No prime of $R/aR$ of dimension $d-1$ contains the image of $I$, since otherwise $\dim R/I\geq d-1$. No prime of $G/a^*G$ of dimension $d-1$ contains all the images of $G_1$, since the quotient by them is a quotient of $G_0$ which has dimension at most $d-2$. A second sufficiently general $k$-linear combination $b=\sum_i\beta_if_i$ avoids all these primes simultaneously and gives the desired inequalities.
\end{proof}

For $q=p^e$ and $n\in \mathbb{Z}$ we abbreviate the $n$-th layer of the density approximant by
$$D_{n,e}=f_{e,R,I,J}\left(\frac{n}{p^e}\right)=\ell\left(\frac{I^n+J^{[q]}}{I^{n+1}+J^{[q]}}\right).$$
We first prove that these layers vary slowly in $n$.
\begin{lemma}
\label[lemma]{lem:layers}
Let $(R,\mathfrak{m},k)$ be a Noetherian local ring of characteristic $p>0$ and dimension $d$, let $I,J$ be ideals with $J$ $\mathfrak{m}$-primary, and assume $\dim R/I\leq d-2$. Then there is a constant $C_0$, independent of $e$ and $n$, such that for $q=p^e$,
$$|D_{n+1,e}-D_{n,e}|\leq C_0q^{d-2}\quad(n\geq0),\qquad D_{0,e}\leq C_0q^{d-2}.$$
In other words, we have
$$|D_{n+1,e}-D_{n,e}|\leq C_0q^{d-2}\quad(n\in \mathbb{Z}).$$
\end{lemma}
\begin{proof}
Completion and complete tensor product with a perfect infinite residue field preserve the lengths in question, as well as $d$ and $\dim R/I$, and make the residue field $F$-finite and infinite. Thus we may assume $R$ is complete, $F$-finite with an infinite coefficient field $k$.

Choose $a,b$ as in \Cref{lem:prime-avoidance}, and then complete them to a system of parameters $a,b,y_1,\ldots,y_{d-2}$. The coefficient field and these parameters give a finite injective map
$$A=k[[U,V,Y_1,\ldots,Y_{d-2}]]\longrightarrow R,$$
where $U,V,Y_i$ act respectively as $a,b,y_i$. Set $B=k[[U,V]]$, fix an $A$-presentation
$$A^v\longrightarrow A^u\longrightarrow R\longrightarrow0$$
and generators $f_1,\ldots,f_z$ of $J$.

For $q=p^e$, let $M_q=R/J^{[q]}$ and equip it with the filtration $F^jM_q=I^jM_q$. This is a finite filtration, compatible with $(U,V)$ because $a,b\in I$. Write
$$N_q=\operatorname{gr}_I(M_q),\qquad D_{n,e}=\dim_k(N_q)_n.$$
We shall prove two bounds, independent of $q$:
$$\dim_kN_q/(a^*,b^*)N_q=O(q^{d-2}),\qquad \dim_k(0:_{M_q}(a,b))=O(q^{d-2}).$$

For the first bound put $G=\operatorname{gr}_I(R)$ and $K=\operatorname{in}_I(J)\subseteq G$. Since $J$ is $\mathfrak{m}$-primary, $G/K=\operatorname{gr}_I(R/J)$ has finite $k$-dimension. For every $q=p^e$ there is an inclusion
$$K^{[q]}\subseteq\operatorname{in}_I(J^{[q]}).$$
Indeed, if $f\in J$ has initial form $f^*$, then either $(f^*)^q=0$, or $f^q$ has $I$-order exactly $q$ times the $I$-order of $f$ and initial form $(f^*)^q$. As $N_q=G/\operatorname{in}_I(J^{[q]})$, this gives a surjection
$$G/(K^{[q]},a^*,b^*)\longrightarrow N_q/(a^*,b^*)N_q.$$
Let $C=G/(a^*,b^*)$, which is of dimension at most $d-2$, and let $\overline{K}$ be the image of $K$. The ideal $\overline{K}$ has finite colength, and elementary Hilbert--Kunz growth gives
$$\ell(C/\overline{K}^{[q]})=O(q^{\dim C})=O(q^{d-2}).$$

For the second bound choose an integer $c\geq1$ with $y_i^c\in J$ for every $i$. Thus $y_i^{cq}$ annihilates $M_q$. The ring
$$A_q=A/(Y_1^{cq},\ldots,Y_{d-2}^{cq})$$
is free over $B$ of rank $r_q=(cq)^{d-2}$. Reducing the fixed $A$-presentation modulo these powers and adding the relations given by multiplication by $f_1^q,\ldots,f_z^q$ produce a presentation
$$(R/(y_1^{cq},\ldots,y_{d-2}^{cq}))^{\oplus z}\oplus B^{vr_q}\to B^{ur_q} \to M_q \to 0.$$
There are $B$-linear surjections $B^{ur_q}\cong A_q^u \to R/(y_1^{cq},\ldots,y_{d-2}^{cq})$. Therefore we get a $B$-presentation
$$B^{(v+uz)r_q}\longrightarrow B^{ur_q}\longrightarrow M_q\longrightarrow0.$$
Each multiplication map lifts to the free module of generators, so the indicated ranks suffice. As $B$ is regular of dimension two,
$$\dim_k(0:_{M_q}(a,b))=\beta_2^B(M_q)\leq\beta_1^B(M_q)\leq(v+uz)r_q=O(q^{d-2}).$$
This proves the second bound.

\Cref{lem:hilbert-function}, applied to the finite-length $B$-module $M_q$ with the filtration $F^jM_q$, now gives a constant $C_0$, independent of both $q$ and $n$, such that
$$|D_{n+1,e}-D_{n,e}|\leq C_0q^{d-2}\qquad(n\geq0),$$
because the two quantities $g=\dim_kN_q/(a^*,b^*)N_q$ and $t=\dim_k(0:_{M_q}(U,V))$ appearing there are both $O(q^{d-2})$. Also
$$D_{0,e}\leq\dim_kN_q/(a^*,b^*)N_q=O(q^{d-2}).$$
So enlarging $C_0$ if necessary, we get $D_{0,e}\leq C_0q^{d-2}$. By definition $D_{n,e}=0$ for $n<0$, so the inequality in the negative case also follows.
\end{proof}

\begin{theorem}
\label[theorem]{thm:smoothness}
Let $(R,\mathfrak{m},k)$ be a Noetherian local ring of characteristic $p>0$ and dimension $d$. Let $I,J\subseteq R$ be ideals with $I+J$ $\mathfrak{m}$-primary, and assume
$$\dim R/I\leq d-2.$$
Then $h'_{R,I,J}$ exists and is locally Lipschitz continuous on all of $\mathbb{R}$. In particular, $f_{R,I,J}=h'_{R,I,J}$ exists on all of $\mathbb{R}$. Moreover, the convergence
$$f_{R,I,J}(s)=\lim_{e \to \infty}\frac{f_{e,R,I,J}(s)}{p^{e(d-1)}}$$
is locally uniform on all of $\mathbb{R}$. In particular, if $J$ is $\mathfrak{m}$-primary, the derivative is globally Lipschitz on $\mathbb{R}$.
\end{theorem}
\begin{proof}
We first assume $J$ is $\mathfrak{m}$-primary. Let $D_{n,e}=f_{e,R,I,J}(n/p^e)$ and let $C_0$ be as in \Cref{lem:layers}. Define $g_e$ to be the unique piecewise-linear function which is linear on $[\frac{n}{q},\frac{n+1}{q}]$ for any $n \in \mathbb{Z}$ and satisfies
$$g_e\left(\frac{n}{q}\right)=\frac{D_{n,e}}{q^{d-1}},\qquad n\in \mathbb{Z},$$
where $D_{n,e}=0$ for $n<0$ as observed in the proof of \Cref{lem:layers}.
All $g_e$ are $C_0$-Lipschitz on $\mathbb{R}$ by \Cref{lem:layers}. Since $J$ is $\mathfrak{m}$-primary, the supports of these $g_e$ are all contained in a common compact set, say $[0,C]$ for some $C>0$. Thus they are uniformly bounded and equicontinuous on $\mathbb{R}$. From the definition of $g_e$ we see $\left|\frac{f_{e,R,I,J}(s)}{p^{e(d-1)}}-g_e(s)\right|=|g_e(\lceil sq \rceil/q)-g_e(s)|\leq C_0/q$, so 
$$f(s)=\lim_{e \to \infty}\frac{f_{e,R,I,J}(s)}{p^{e(d-1)}}=\lim_{e \to \infty}g_e(s)$$
exists outside countably many points; since every $g_e$ is $C_0$-Lipschitz continuous, so is $f(s)$ on its domain. Such $f$ can be extended to a Lipschitz continuous function $\tilde{f}$ on $\mathbb{R}$, and we have
$$h(s)=\int_0^sf(t)dt=\int_0^s\tilde{f}(t)dt.$$
This implies $h$ is $C^1$ and $h'=\tilde f$ is continuous everywhere. By a result of Meng and Mukhopadhyay \cite[Thm.~5.9(2)]{MM}, whenever $h'$ exists, the density function exists and coincides with $h'$; hence $f(s)=\lim_{e \to \infty}g_e(s)$ exists and is continuous everywhere. An easy argument in analysis says if $g_e \to f$ pointwise and all the $g_e$ are equicontinuous, then the convergence is also uniform on any compact set. Also $\frac{f_{e,R,I,J}}{p^{e(d-1)}}-g_e \to 0$ is uniform, so $\frac{f_{e,R,I,J}}{p^{e(d-1)}} \to f$ is uniform on $[0,T]$ for any $T>C$, hence on all of $\mathbb{R}$ because outside $[0,T]$, these approximants all vanish.

Now suppose $J$ is not $\mathfrak{m}$-primary. Replace $J$ with $J_N=J+\mathfrak{m}^N$; then $f_{e,R,I,J}$, $g_e$, $f$ and $h$ are unaffected for $-\infty<s<C'N$ for some fixed $C'>0$. Therefore, for any fixed compact set $K$ we may take $N$ large enough so that $K \subset (-\infty,C'N)$, then the result of $h_{R,I,J_N}$ on $K$ leads to the result on $h_{R,I,J}$. 
\end{proof}
One might expect that, since codimension two implies the $h$-function is $C^1$, codimension three implies the $h$-function is $C^2$, codimension four implies the $h$-function is $C^3$, until codimension $d$ implies the $h$-function is $C^{d-1}$. We caution the reader that one cannot expect further smoothness; see \Cref{exa:segrecounterexample}.

\begin{lemma}
\label[lemma]{lem:segre-frobenius}
Let $S_1,\ldots,S_r$ be standard graded rings over a common field $k$ of characteristic $p>0$, and let $J_i\subseteq S_i$ be homogeneous ideals, all generated by elements of one and the same degree $n$, with $\ell(S_i/J_i)<\infty$. Put $S=\#_{i=1}^rS_i$ and $J=\#_{i=1}^rJ_i$. Then for every $q=p^e$,
$$J^{[q]}=\#_{i=1}^r(J_i^{[q]}),$$
or equivalently $(S/J^{[q]})_N=\otimes_{i=1}^r(S_i/J_i^{[q]})_N$ for every $N\geq0$.
\end{lemma}
\begin{proof}
Choose homogeneous generators $g_{i1},\ldots,g_{i\mu_i}$ of $J_i$, all of degree $n$, and set $V_i=\operatorname{span}_k\{g_{ij}^q:1\leq j\leq\mu_i\}\subseteq (S_i)_{nq}$. Since characteristic $p$ implies $(\sum_\alpha c_\alpha h_\alpha)^q=\sum_\alpha c_\alpha^qh_\alpha^q$, the ideal $J_i^{[q]}$ is generated by $g_{i1}^q,\ldots,g_{i\mu_i}^q$, hence
$$(J_i^{[q]})_{nq+m}=(S_i)_mV_i\qquad(m\geq0).$$
On the other hand, $S_m=\otimes_{i=1}^r(S_i)_m$ and
$$J_{n+m}=\otimes_{i=1}^r(J_i)_{n+m}=\left(\otimes_{i=1}^r(S_i)_m\right)\left(\otimes_{i=1}^r(J_i)_n\right)=S_mJ_n,$$
so $J$ is generated by $J_n=\otimes_i(J_i)_n$, which is spanned by the pure tensors $\otimes_i g_{ij_i}$. The same Frobenius additivity shows that $J^{[q]}$ is generated by their $q$-th powers $\otimes_i g_{ij_i}^q$, that is, by $\otimes_i V_i\subseteq S_{nq}$. Therefore,
$$(J^{[q]})_{nq+m}=S_m\left(\otimes_{i=1}^rV_i\right)=\otimes_{i=1}^r\left((S_i)_mV_i\right)=\otimes_{i=1}^r(J_i^{[q]})_{nq+m}=\left(\#_{i=1}^rJ_i^{[q]}\right)_{nq+m}.$$
Both sides vanish in degree $N<nq$, so the two ideals coincide.
\end{proof}
\begin{remark}
The hypothesis of \Cref{lem:segre-frobenius} that all generators have a single degree is necessary. Take $r=2$, $S_i=k[x_i,y_i]$ and $J_i=(x_i,y_i^2)$, generated in degrees $1$ and $2$, and put $R=\#_{i=1}^2S_i$. Then $J=\#_{i=1}^2J_i\subseteq R$ is generated by $z=x_1\otimes x_2\in R_1$ and by $R_2$, so in degree $2q$
$$(J^{[q]})_{2q}=(x_1^q(S_1)_q)\otimes(x_2^q(S_2)_q)+V_1\otimes V_2,\qquad V_i=\operatorname{span}_k\{x_i^{2q},x_i^qy_i^q,y_i^{2q}\},$$
while $\#_i(J_i^{[q]})_{2q}=M_1\otimes M_2$ with $M_i=x_i^q(S_i)_q+ky_i^{2q}$. The element $\xi=x_1^{q+1}y_1^{q-1}\otimes y_2^{2q}$ lies in $M_1\otimes M_2$ but not in $(J^{[q]})_{2q}$: choose a functional $\phi$ on $(S_1)_{2q}$ vanishing on $V_1$ with $\phi(x_1^{q+1}y_1^{q-1})=1$ and a functional $\psi$ on $(S_2)_{2q}$ vanishing on $x_2^q(S_2)_q$ with $\psi(y_2^{2q})=1$; then $\phi\otimes\psi$ annihilates both summands above but not $\xi$. Thus $\#_i(J_i^{[q]})\supsetneq J^{[q]}$ when the $J_i$'s are not equigenerated.
\end{remark}

\begin{example}
\label[example]{exa:segrecounterexample}
Let $t \geq 3$ be any integer, $r=t-1$,
$$S_i=k[x_i,y_i],S=\#_{i=1}^rS_i=\oplus_{n\geq 0}\otimes_{i=1}^rk[x_i,y_i]_n$$
and denote the homogeneous maximal ideal of $S_i,S$ by $\mathfrak{m}_i,\mathfrak{m}$ respectively. Let $I_i=\mathfrak{m}_i,J_i=(x_i^3,x_i^2y_i,y_i^3),I=\#_{i=1}^rI_i,J=\#_{i=1}^rJ_i$. Then
$$f_{S_i,I_i,J_i}(s)=\begin{cases}
0 &  s \leq 0\\
s & 0 \leq s \leq 3\\
9-2s & 3 \leq s \leq 4\\
5-s & 4 \leq s \leq 5\\
0 & s \geq 5
\end{cases},  f_{S_i,I_i,0}-f_{S_i,I_i,J_i}(s)=\begin{cases}
0 & s \leq 3\\
3s-9 & 3 \leq s \leq 4\\
2s-5 & 4 \leq s \leq 5\\
s & s \geq 5.
\end{cases}$$
Trivedi's formula on Segre product \cite[Prop.~2.17]{Trivedi}, combined with \Cref{lem:segre-frobenius}, gives
$$f_{S,I,0}-f_{S,I,J}=(f_{S_i,I_i,0}-f_{S_i,I_i,J_i})^r,f_{S,I,0}=f_{S_i,I_i,0}^r=(s)_+^r.$$
It is easy to see the derivative of $f_{S_i,I_i,0}-f_{S_i,I_i,J_i}$ has a jump at $s=4$, while the value at $s=4$ is non-zero; taking $r$-th power still gives a jump of the derivative at $s=4$. On the other hand, $f_{S,I,0}$ is $C^\infty$-smooth at $s=4$. Therefore, $f_{S,I,J}$ is not even $C^1$ at $s=4$. We may also find such an example where $I$ is a parameter ideal, by replacing $I=\mathfrak{m}$ with its minimal reduction. We also notice that here $f'$ has a jump at $s=4$, which is strictly inside its support.
\end{example}

\subsection{$s$-closure idempotence}
A classical theorem of Rees \cite{Rees} says that the Hilbert-Samuel multiplicity characterizes integral closure: for $\mathfrak{m}$-primary ideals $I\subseteq J$, if $\overline I=\overline J$, then $e(I,R)=e(J,R)$, and when $R$ is formally equidimensional, the converse holds. Its characteristic-$p$ analogue for tight closure is due to Hochster and Huneke \cite[Thm.~8.17]{HH}: $I^*=J^*$ implies $e_{HK}(I,R)=e_{HK}(J,R)$ without any assumption on $R$, and when $R$ is a complete local domain, the converse holds for $\mathfrak{m}$-primary ideals $I\subseteq J$. In this sense $e$ characterizes integral closure and $e_{HK}$ characterizes tight closure: equality of the multiplicity detects equality of the corresponding closure.

Now we seek an analogue of closure for the $s$-multiplicity or $h$-function.
Taylor \cite[Def.~3.5]{TaylorInterp} defines the $s$-multiplicity
$$e_s(I)=\lim_{e \to \infty}\frac{\ell(R/(I^{\lceil sq\rceil}+I^{[q]}))}{q^d\mathcal{H}_s(d)},$$
where $\mathcal{H}_s(d)$ is the $h$-function of a $d$-dimensional regular local ring, and proves that it interpolates between $e(I,R)$ and $e_{HK}(I,R)$. Here $s$ is regarded as a parameter; the number $\mathcal{H}_s(d)$ in the denominator is the value of that $h$-function at $s$, so $\mathcal{H}_s(d)$ and $e_s(I)$ are actually functions of the parameter. For $s\geq1$, Taylor defined the weak $s$-closure in \cite[Def.~4.1]{TaylorInterp}
$$I^{\{s\}}=\{x\in R:\text{there is }c\in R^\circ\text{ with }cx^q\in I^{\lceil sq\rceil}+I^{[q]}\text{ for all }q=p^e\gg0\},$$
where $R^\circ$ is the complement of the union of the minimal primes, and the $s$-closure $I^{\mathrm{cls}}$ (See \cite[Def.~4.3]{TaylorInterp}) is the stable value of the chain
$$I\subseteq I^{\{s\}}\subseteq (I^{\{s\}})^{\{s\}}\subseteq\cdots.$$
One has $I^*\subseteq I^{\{s\}}\subseteq I^{\mathrm{cls}}\subseteq\overline I$, and the closures interpolate between integral closure and tight closure. If $x\in I^{\{s\}}$, then $e_s(I+(x))=e_s(I)$; the converse, called property $(SM_s)$, is proved for $F$-finite complete unmixed rings in \cite[Thm.~4.7]{TaylorS}. This is the Rees-type characterization, and unmixedness is in general necessary since it is needed for the corresponding characterizations of tight closure and integral closure.

Now we turn to the question when $I^{\{s\}}=I^{\mathrm{cls}}$, that is, the operation $I \to I^{\{s\}}$ is idempotent. Taylor proved the idempotence in several cases: cases where $(SM_s)$ holds since $(SM_s)$ implies $(ID_s)$; $s=1$, where the weak $1$-closure is integral closure; $s\geq\mu(I)$ or $s>\mu(J)$ for a reduction $J$ of $I$, where the weak $s$-closure is tight closure; and ideals satisfying left-continuity or left-stability conditions in the parameter $s$, including classes describable using rational powers. The general question whether $I^{\{s\}}=I^{\mathrm{cls}}$ for every $s$ and every ideal is left open in \cite{TaylorS}. After Taylor's work, a result of Ma-Zuo \cite[Prop.~4.7]{MaZuoGrowth} works out the idempotence for parameter ideals in a power series ring of characteristic $p$. The result is applied to obtain a noncontainment statement for ideal quotients and $s$-closures \cite[Thm.~4.8]{MaZuoGrowth}, which yields their bounds on the quotient of the Milnor number by the Tjurina number \cite[Cor.~4.10]{MaZuoGrowth}.

Now we prove that in general, for $s \geq 1$, weak $s$-closure is idempotent, hence coincides with $s$-closure. The method of proof actually yields a stronger result: every sequence $(\nu_e)$ with $\nu_e\geq p^e$ for $e\gg0$ gives an idempotent closure operation.
\begin{lemma}
\label[lemma]{lem:integral-closure}
Suppose $c\in R^\circ$ and $cx^n\in I^n$ for an unbounded set of positive integers $n$. Then $x\in\overline I$.
\end{lemma}
\begin{proof}
Set $A=R[It]\subset R[t]$ and $y=xt$. The assumption says there are infinitely many elements of the form $cy^n$ lying in $A$. They generate an $A$-ideal, and since $A$ is Noetherian, this ideal is finitely generated, say, generated by $cy^{n_1},\ldots,cy^{n_r}$. We can then choose $cy^n \in A$ such that $n>\max_i n_i$, then $cy^n \in (cy^{n_1},\ldots,cy^{n_r})A$. There is an equality
$$cy^n=\sum_i b_i cy^{n_i},\qquad b_i\in A.$$
Take its homogeneous degree-$n$ part and write $(b_i)_{n-n_i}=a_i t^{n-n_i}$ with $a_i\in I^{n-n_i}$. Comparison of the coefficient of $t^n$ gives
$$c\left(x^n-\sum_i a_ix^{n_i}\right)=0.$$
Let $F(X)=X^n-\sum_i a_iX^{n_i}$. Because $c$ avoids every minimal prime, $cF(x)=0$ implies that $F(x)$ lies in every minimal prime, hence is nilpotent, so $F(x)^N=0$ for some $N$. The polynomial $F(X)^N$ is monic, and its coefficient of $X^{nN-j}$ lies in $I^j$ by the same weighted coefficient property of $F$. It is therefore an equation of integral dependence for $x$ over $I$.
\end{proof}
\begin{lemma}
\label[lemma]{lem:uniform-power}
If $I\subseteq J\subseteq\overline I$, there exist $d\in R^\circ$ and an integer $r\geq1$ such that $dJ^n\subseteq I^n$ for all $n\geq r$.
\end{lemma}
\begin{proof}
The integrality implies that there is $r_0 \in \mathbb{N}$ such that
$$J^n=I^{n-r}J^r\qquad(n\geq r\geq r_0).$$
If a minimal prime $P$ contains $I$, it also contains $J$, since $J\subseteq\overline I$. The zero-dimensional Noetherian local ring $R_P$ is Artinian, so $(J^r)_P=0$ for all sufficiently large $r$. Choose one $r\geq\max\{r_0,1\}$ that works at all such minimal primes and put
$$K=I^r+\operatorname{Ann}_R(J^r).$$
This ideal is not contained in any minimal prime: if $I\not\subseteq P$, then $I^r\not\subseteq P$; if $I\subseteq P$, finite generation of $J^r$ and $(J^r)_P=0$ give a single annihilator of $J^r$ outside $P$. Finite prime avoidance therefore gives $d\in K\cap R^\circ$. Write $d=a+b$ with $a\in I^r$ and $bJ^r=0$. For every $n\geq r$,
$$dJ^n=aJ^n\subseteq I^rI^{n-r}J^r\subseteq I^n.$$
\end{proof}
We cannot expect the same conclusion for all $n\geq 1$: for $R=k[\varepsilon]/(\varepsilon^2)$, $I=0$ and $J=(\varepsilon)$, no member of $R^\circ$ can annihilate $J$ itself, although all sufficiently high powers of $J$ are zero.

\begin{theorem}
Let $(\nu_e)$ be a sequence of nonnegative integers with $\nu_e\geq p^e$ for all sufficiently large $e$, and define
$$C_\nu(I)=\{x\in R:\text{there is }c\in R^\circ\text{ with }cx^{p^e}\in I^{\nu_e}+I^{[p^e]}\text{ for all }e\gg0\}.$$
Then $C_\nu$ is an idempotent closure operation on ideals.
\end{theorem}
\begin{proof}Every such $C_\nu(I)$ is an ideal: multiply witnesses for a sum and use $(x+y)^{p^e}=x^{p^e}+y^{p^e}$. To prove $C_\nu(\bullet)$ is a closure operation, we need to prove $I \subset C_\nu(I)$ (Extensivity), $C_\nu(C_\nu(I))=C_\nu(I)$ (idempotence), and $I \subset J \Rightarrow{} C_{\nu}(I) \subset C_{\nu}(J)$ (monotonicity). Extensivity and monotonicity follow from the Frobenius-power summand and the monotonicity of ideal powers. For large $e$ the mixed ideal is contained in $I^{p^e}$, so \Cref{lem:integral-closure} gives $C_\nu(I)\subseteq\overline I$.

Set $J=C_\nu(I)$ and choose generators $y_1,\ldots,y_m$ of $J$. Since $J^{[p^e]}=(y_1^{p^e},\ldots,y_m^{p^e})$, multiplying their witnesses produces one $c\in R^\circ$ and one threshold such that
$$cJ^{[p^e]}\subseteq I^{\nu_e}+I^{[p^e]}$$
for every $e$ beyond that threshold. By \Cref{lem:uniform-power} choose a fixed $d\in R^\circ$ and $r$ with $dJ^n\subseteq I^n$ for $n\geq r$. If $x\in C_\nu(J)$ has fixed witness $b\in R^\circ$, then for all sufficiently large $e$, writing $q=p^e$, one has $\nu_e\geq q\geq r$ and
$$bcdx^q\in cdJ^{\nu_e}+cdJ^{[q]}\subseteq cI^{\nu_e}+d\left(I^{\nu_e}+I^{[q]}\right)\subseteq I^{\nu_e}+I^{[q]}.$$
The multiplier $bcd$ is fixed and remains in $R^\circ$, hence $x\in C_\nu(I)$ and $C_\nu(C_\nu(I)) \subset C_\nu(I)$. Extensivity proves the opposite inclusion and idempotence.
\end{proof}
Taking $\nu_e=\lceil sp^e\rceil$ gives $C_\nu(I)=I^{\{s\}}$ and proves the following theorem.
\begin{theorem}
\label[theorem]{thm:idempotence}
For every Noetherian ring $R$ of characteristic $p>0$, every ideal $I$ and every real $s\geq1$,
$$(I^{\{s\}})^{\{s\}}=I^{\{s\}}=I^{\mathrm{cls}}.$$
\end{theorem}
Thus in the definition of $s$-closure, a single weak $s$-closure operation suffices. Note that no locality, reducedness, excellence, unmixedness, $F$-finiteness, primary-ideal assumption or rationality of $s$ is required in the statement.
\begin{remark}
For $s \in [1,\infty)$, we see $I^{\{s\}}=I^{\mathrm{cls}}=\overline{I}$ when $s=1$ and $I^{\{s\}}=I^{\mathrm{cls}}=I^*$ for $s\geq\mu(I)$, or more generally for $s>\mu(Q)$ whenever $Q$ is a reduction of $I$. For $0<s<1$ things are different. The weak $s$-closure is defined only for $s\geq1$ in \cite[Def.~4.1]{TaylorInterp}; here we use the same formula for $0<s<1$. For example, we assume $\operatorname{ht}I>0$. For $r=a/b \in \mathbb{Q}_+$, $a,b \in \mathbb{N}$, the rational power of an ideal $I$ is
$$I_r=\{x \in R:x^b \in \overline{I^a}\}.$$
We see $x \in I_r$ if and only if there is $c \in R^\circ$ such that there are infinitely many $n$ satisfying $cx^n \in I^{\lceil rn \rceil}$ \cite[Lem.~2.8]{TaylorS}. Therefore, if $s<1$ and $s \in \mathbb{Q}$, then $I^{\{s\}}=I_s$ is the rational power, and $I \to I^{\{s\}}$ is not an idempotent operation on all ideals.   
\end{remark}

\section*{AI disclosure}
During the preparation of this work the author used ChatGPT 6 (OpenAI) and WorkBuddy 5.13.2 (Tencent) as research assistants to conduct a literature review, search for examples and counterexamples relevant to the questions the author posed, develop and check the arguments, and proofread the manuscript. The author formulated the questions, supplied guidance and references, proposed extensions, evaluated and revised AI-generated arguments, and prepared the final exposition. The author takes full responsibility for the mathematical content and presentation of this work.


\end{document}